\documentclass[11pt]{article}
\usepackage[letterpaper,margin=1in]{geometry}
\usepackage[T1]{fontenc}
\usepackage[utf8]{inputenc}
\usepackage{lmodern,microtype}
\usepackage{cite}
\usepackage{amsmath,amssymb,amsfonts,amsthm}
\usepackage{algorithmic}
\usepackage{array}
\usepackage{booktabs}
\usepackage{enumitem}
\usepackage{cite}
\usepackage{url}
\usepackage{xspace}
\usepackage{balance}
\usepackage{hyperref}
\usepackage{tikz}
\usepackage[table]{xcolor}
\usepackage{subcaption}
\usetikzlibrary{arrows.meta,positioning,fit,backgrounds,calc}
\definecolor{ballouter}{HTML}{D23E4E}
\definecolor{ballmiddle}{HTML}{DB8C57}
\definecolor{landmarkyellow}{HTML}{ECBF40}
\definecolor{CommonBlue}{HTML}{7AC1F3}
\definecolor{EdgeGray}{RGB}{75,75,75}
\definecolor{ink}{HTML}{243247}
\definecolor{darkred}{HTML}{AB2346}
\definecolor{gridlines}{HTML}{64748B}
\usepackage{graphicx}
\usepackage{multirow}
\usepackage{multicol}
\usepackage{textcomp}
\def\BibTeX{{\rm B\kern-.05em{\sc i\kern-.025em b}\kern-.08em
    T\kern-.1667em\lower.7ex\hbox{E}\kern-.125emX}}

\newcommand{\dist}{\operatorname{dist}}
\newcommand{\MD}{\operatorname{MD}}

\newcommand{\bits}{\{0,1\}}

\newcommand{\aminerdm}{\textsc{adm}\xspace}
\newcommand{\copenhagen}{\textsc{cphfb}\xspace}
\newcommand{\crime}{\textsc{crm}\xspace}
\newcommand{\csphd}{\textsc{csphd}\xspace}
\newcommand{\diseasome}{\textsc{dss}\xspace}
\newcommand{\filmtrust}{\textsc{ftr}\xspace}
\newcommand{\hosford}{\textsc{hsf}\xspace}
\newcommand{\house}{\textsc{h104}\xspace}
\newcommand{\kdl}{\textsc{kdl}\xspace}
\newcommand{\netscience}{\textsc{nsci}\xspace}
\newcommand{\nzcollab}{\textsc{nzc}\xspace}
\newcommand{\pokemon}{\textsc{pkm}\xspace}
\newcommand{\pollination}{\textsc{pln}\xspace}
\newcommand{\slovcs}{\textsc{slcs}\xspace}
\newcommand{\pshs}{\textsc{pshs}\xspace}
\newcommand{\wikiscience}{\textsc{wks}\xspace}

\newcommand{\optimum}{\textsc{opt}\xspace}
\newcommand{\nonzeros}{\textsc{nzr}\xspace}
\newcommand{\presolve}{\textsc{psl}\xspace}
\newcommand{\runtime}{\textsc{rtm}\xspace}
\newcommand{\gap}{\textsc{gap}\xspace}
\newcommand{\standardf}{\textsc{std-f}\xspace}
\newcommand{\compactf}{\textsc{ch-f}\xspace}
\newcommand{\compactplusf}{\textsc{ch$^\textsc{c}$-f}\xspace}
\newcommand{\compactplusplusf}{\textsc{ch$^{\textsc{cr}}$-f}\xspace}
\newcommand{\maskgnn}{\textsc{mask-gnn}\xspace}
\newcommand{\oom}{\textsc{oom}\xspace}
\newcommand{\tlr}{\textsc{tlr}\xspace}

\newcommand{\vero}{\ensuremath{\bullet}}
\newcommand{\falso}{\ensuremath{\circ}}

\newtheorem{theorem}{Theorem}
\newtheorem{lemma}{Lemma}
\newtheorem{proposition}{Proposition}

\newtheorem{definition}{Definition}

\begin{document}
\title{Computing the Metric Dimension of a Graph by Sparse ILP Formulation
}

\author{Andrea D'Ascenzo \\
Department of Computer Science \\
Gran Sasso Science Institute\\
L'Aquila, Italy
}

\date{andrea.dascenzo@gssi.it\\0000-0001-5612-0798}

\maketitle

\begin{abstract}
The metric dimension of a graph is the minimum cardinality of a set of vertices whose distance vectors uniquely identify every vertex of the graph.
It has applications in locating the source of a network spread, graph identification, machine-learning tasks such as graph representation learning, genomic classification, anomaly detection, and in general to those applications that rely on graph embeddings.
The problem is NP-hard, and the best known general approximation guarantee is logarithmic in the number of vertices.
Although the problem admits a natural integer linear programming (ILP) formulation, exact optimization is challenging because the formulation contains one constraint for every pair of vertices and can become dense even on small graphs. This paper investigates complementary formulation and sparsification techniques for exact metric-dimension computation. We exploit a complement-based representation of pairwise constraints to obtain a hybrid strategy that selects between direct and complement rows according to their sparsity.
For bipartite graphs, we use parity to eliminate constraints for vertex pairs in opposite partitions, further reducing the formulation size. 
Computational experiments compare the proposed formulation with the standard one and with GNN-based methods, and demonstrate that the former can solve instances that were previously computationally intractable faster and to proven optimality than compared methods.
\end{abstract}

\section*{Keywords}
Metric dimension, integer linear programming, graph embedding, algorithm engineering.

\section{Introduction}
\begin{figure}
    \centering
      \resizebox{.7\linewidth}{!}{
      \begin{tikzpicture}[font=\sffamily, line cap=round, line join=round]

            \begin{scope}[shift={(0,0)}]
            \draw[gridlines, line width=1.25pt]
            (0.95,3.78) -- (2.25,3.78) -- (1.60,2.70) -- cycle;
            \draw[gridlines, line width=1.25pt]
            (1.60,2.70) -- (1.9,1.75) -- (2.7,2.48) -- (3.55,1.45);

            \foreach \name/\x/\y in {
            b/2.25/3.78,
            c/1.60/2.70,
            d/1.85/1.75,
            f/3.55/1.45
            }{
            \node[circle, fill=white, draw=black, line width=1pt,
                  minimum size=6.2mm, inner sep=0pt, text=ink,
                  font=\small\bfseries] at (\x,\y) {$\name$};
            }

            \node[circle, fill=landmarkyellow, draw=ink, line width=1.15pt,
            minimum size=7mm, inner sep=0pt, text=ink,
            font=\small\bfseries] at (0.95,3.78) {$a$};
            \node[circle, fill=CommonBlue, draw=ink, line width=1.15pt,
            minimum size=7mm, inner sep=0pt, text=ink,
            font=\small\bfseries] at (2.75,2.48) {$e$};
            \end{scope}

            \draw[-{Latex[length=2.5mm]}, ink, line width=1.2pt]
            (3.5,2.85) -- (4.38,2.85);
            \begin{scope}[shift={(4.55,0)}]
            \def\xzero{0.72}
            \def\yzero{1.18}
            \def\unit{0.92}

            \draw[-{Latex[length=2.3mm]}, ink, line width=1pt]
            (\xzero,\yzero) -- (5.25,\yzero)
            node[below=5pt, font=\small, text=ink] {$\dist(v,a)$};
            \draw[-{Latex[length=2.3mm]}, ink, line width=1pt]
            (\xzero,1.1) -- (\xzero,4.70);
            \node[rotate=90, font=\small, text=ink] at (0.07,4.25) {$\dist(v,e)$};

            \foreach \xval in {0,1,2,3,4}{
            \draw[gridlines, line width=.45pt]
                  ({\xzero+\xval*\unit},\yzero) --
                  ({\xzero+\xval*\unit},4.25);
            \draw[ink, line width=.7pt]
                  ({\xzero+\xval*\unit},{\yzero-.045}) --
                  ({\xzero+\xval*\unit},{\yzero+.045});
            \node[below=2pt, font=\scriptsize, text=ink]
                  at ({\xzero+\xval*\unit},\yzero) {$\xval$};
            }
            \foreach \yval in {1,2,3}{
            \draw[gridlines, line width=.45pt]
                  (\xzero,{\yzero+\yval*\unit}) --
                  ({\xzero+4*\unit},{\yzero+\yval*\unit});
            \draw[ink, line width=.7pt]
                  ({\xzero-.045},{\yzero+\yval*\unit}) --
                  ({\xzero+.045},{\yzero+\yval*\unit});
            \node[left=3pt, font=\scriptsize, text=ink]
                  at (\xzero,{\yzero+\yval*\unit}) {$\yval$};
            }

            \node[circle, fill=landmarkyellow, draw=ink, line width=1pt,
            minimum size=3.2mm, inner sep=0pt]
            (pt-a) at (\xzero,{\yzero+3*\unit}) {};
            \node[font=\small\bfseries, text=ink, fill=white, inner sep=1pt,
            anchor=south east] at ($(pt-a)+(10pt,3pt)$) {$a$};

            \node[circle, fill=darkred, draw=white, line width=.6pt,
            minimum size=3.2mm, inner sep=0pt]
            (pt-b) at ({\xzero+\unit},{\yzero+3*\unit}) {};
            \node[font=\small\bfseries, text=ink, fill=white, inner sep=1pt,
            anchor=south west] at ($(pt-b)+(2pt,3pt)$) {$b$};

            \node[circle, fill=darkred, draw=white, line width=.6pt,
            minimum size=3.2mm, inner sep=0pt]
            (pt-c) at ({\xzero+\unit},{\yzero+2*\unit}) {};
            \node[font=\small\bfseries, text=ink, fill=white, inner sep=1pt,
            anchor=east] at ($(pt-c)+(-4pt,0)$) {$c$};

            \node[circle, fill=darkred, draw=white, line width=.6pt,
            minimum size=3.2mm, inner sep=0pt]
            (pt-d) at ({\xzero+2*\unit},{\yzero+\unit}) {};
            \node[font=\small\bfseries, text=ink, fill=white, inner sep=1pt,
            anchor=north east] at ($(pt-d)+(-2pt,-3pt)$) {$d$};

            \node[circle, fill=CommonBlue, draw=ink, line width=1pt,
            minimum size=3.2mm, inner sep=0pt]
            (pt-e) at ({\xzero+3*\unit},\yzero) {};
            \node[font=\small\bfseries, text=ink, fill=white, inner sep=1pt,
            anchor=south west] at ($(pt-e)+(4pt,3pt)$) {$e$};

            \node[circle, fill=darkred, draw=white, line width=.6pt,
            minimum size=3.2mm, inner sep=0pt]
            (pt-f) at ({\xzero+4*\unit},{\yzero+\unit}) {};
            \node[font=\small\bfseries, text=ink, fill=white, inner sep=1pt,
            anchor=west] at ($(pt-f)+(4pt,0)$) {$f$};
            \end{scope}

            \end{tikzpicture}
      }
      \caption{A graph with its resolving set $R = \{a,e\}$ and the vertex embedding in the $|R|$-dimensional space.}
      \label{fig:md}
\end{figure}
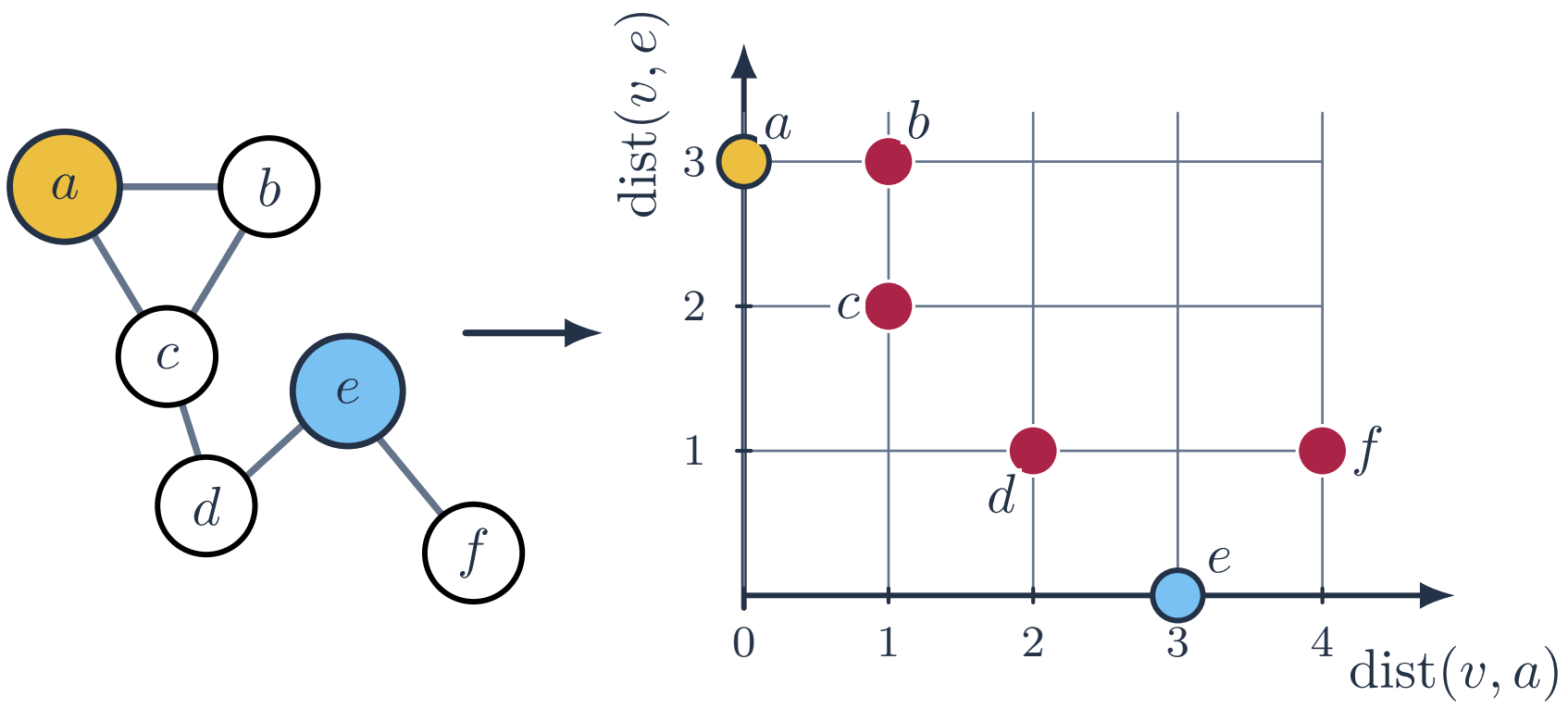

The metric dimension of a graph is a fundamental graph invariant arising from the problem of identifying vertices by their distances to a selected set of landmarks~\cite{kuziak2021metric,tillquist2023getting,gao2025metric}. Given a graph $G=(V,E)$, a landmark set $R\subseteq V$ assigns each vertex $v\in V$ a distance vector
\[
  \mathbf{d}_R(v)
  =
  \bigl(\dist(v,r)\bigr)_{r\in R}.
\]
The set $R$ is resolving if these vectors are distinct for every pair of distinct vertices. The metric dimension, denoted $\MD(G)$, is the minimum size of a resolving set.
Figure~\ref{fig:md} shows a graphical example.

In graph theory, the concept of metric dimension was introduced separately by Slater in 1975~\cite{slater1975leaves} and by Harary and Melter in 1976~\cite{harary1976metric}.
The decision problem associated with metric dimension is NP-complete, as it reduces to both 3-SAT and the three-dimensional matching problem~\cite{tillquist2023getting}.
Hauptmann, Schmied, and Viehmann~\cite{DBLP:journals/jda/HauptmannSV12} give an \(1+(1+o(1))\ln n\)-approximation via the information content heuristic (ICH), and show that this logarithmic guarantee is essentially optimal unless \(\mathrm{NP}\subseteq\mathrm{DTIME}(n^{O(\log\log n)})\).
Moreover, no \(o(\log n)\)-approximation exists unless \(\mathrm{P}=\mathrm{NP}\)~\cite{DBLP:journals/jsac/BeerliovaEEHHMR06}.

Despite these hardness results, metric dimension has found applications in a wide range of areas, including network localization and navigation, facility placement, graph identification, DNA-sequence classification, structural feature construction, and position-aware graph neural networks~\cite{DBLP:conf/bcb/TillquistL19,tillquist2023getting,DBLP:journals/ijon/Sun23}.
In such applications, heuristic algorithms or ad-hoc routines for problem specific graphs are used to get a feasible solution~\cite{DBLP:journals/eor/MladenovicKKC12,DBLP:conf/bcb/TillquistL19,DBLP:journals/coap/KraticaKC09}.
More broadly, assigning each vertex \(v\in V\) a vector \(\mathbf{z}_v\in\mathbb{R}^d\) is a well-established approach to graph representation learning in data mining and machine learning. Such graph embedding methods aim to encode selected properties of the graph, such as neighborhood relationships or structural similarity, in a low-dimensional vector space. The seminal work \textit{node2vec} learns node representations from biased random walks, using the resulting node-context relationships to capture graph structure~\cite{DBLP:conf/kdd/GroverL16}. In this respect, metric-dimension-based embeddings aim to encode vertices' distance profiles to a small set of landmarks, capturing the graph's metric structure in a low-dimensional vector space~\cite{DBLP:conf/bcb/TillquistL19,tillquist2023getting}.
 
In this work, we improve the standard integer linear programming (ILP) formulation for the metric dimension problem. Our interest in ILP-based methods is multifold: they can certify optimality and return both the metric dimension and an associated resolving set. They require no preprocessing or training/testing phases and accommodate arbitrary cost functions. Moreover, when a hard instance cannot be solved to optimality within a practical time limit, an ILP solver can provide lower and upper bounds on the optimum, offering a measure of solution quality. Finally, ILP-based methods can generate ground-truth solutions for training supervised methods and evaluating heuristic and approximation algorithms. 

The standard ILP formulation~\cite{currie2001metric} introduces one binary decision variable per candidate landmark and one resolving, covering constraint for every pair of vertices. This approach is conceptually straightforward, but the resulting constraint matrix can be large and dense, with the number of nonzero coefficients growing rapidly.

Our focus is to provide a more compact and sparser model. To do so, we represent pairwise constraints using either the set of distinguishing landmarks or its complement, and use a hybrid strategy that selects the representation with fewer nonzero coefficients. Moreover, for the specific case of bipartite graphs, a further reduction can be obtained by parity arguments, which allow us to eliminate additional pairwise constraints.
The contributions of this paper are as follows:

\begin{enumerate}[leftmargin=*]
  \item We present a complement-based representation of the standard metric-dimension ILP and a hybrid row-selection strategy that minimizes the number of coefficients used for each pairwise resolving constraint.

  \item We note that, for bipartite graphs, pairwise constraints between vertices in opposite partitions are redundant.

  \item We report computational observations for incorporating these inequalities and show that the compact formulation solves instances that the standard formulation cannot handle.

  \item We compare our exact formulations with existing GNN-based approaches and show that the latter struggle to find feasible resolving sets on real-world complex networks.

  \item As a by-product, we provide optimal solutions for the tested instances, which can serve as ground-truth data for training supervised learning methods.
\end{enumerate}

% ============================================================
\section{Preliminaries and standard formulation}
\label{sec:prelim}
% ============================================================

Let $G=(V,E)$ be a connected, undirected graph with $|V|=n$. For vertices $u,v\in V$, let $\dist(u,v)$ denote their shortest-path distance.

\begin{definition}
A set $R\subseteq V$ is a \emph{resolving set} if, for every distinct pair $u,v\in V$, there exists $w\in R$ such that
\[
  \dist(u,w)\neq \dist(v,w).
\]
The minimum cardinality of a resolving set is the \emph{metric dimension} $\MD(G)$. The vertices in $R$ are referred to as \textit{landmarks}.
\end{definition}

For each candidate landmark $w\in V$, define the set of vertex pairs distinguished by $w$:
\[
  S_w =
  \left\{
    \{u,v\}\subseteq V:
    \dist(u,w)\neq\dist(v,w)
  \right\}.
\]
Equivalently, for every distinct $u,v\in V$, define
\[
  D(u,v)
  =
  \left\{
    w\in V:
    \dist(u,w)\neq\dist(v,w)
  \right\}.
\]
Thus, $D(u,v)$ is the set of landmarks capable of distinguishing the pair $(u,v)$.

Let $x_w\in\bits$ indicate whether vertex $w$ is selected as a landmark. The standard ILP formulation~\cite{currie2001metric} is
\begin{align}
  \min \quad
  & \sum_{w\in V} x_w
  \label{eq:standard-objective}\\
  \text{s.t.}\quad
  & \sum_{w\in D(u,v)}x_w \geq 1,
    && \forall\, u,v\in V,\ u<v,
  \label{eq:standard-pair}\\
  & x_w\in\bits,
    && \forall\,w\in V.
  \label{eq:standard-binary}
\end{align}

Resolving constraints~\eqref{eq:standard-pair} require to select at least one landmark from the set of distinguishers $D(u,v)$, for each pair of vertices $u,v \in V$. Hence, feasible solutions correspond exactly to resolving sets.
The model contains $n$ binary variables and $\binom{n}{2}$ pairwise constraints.

The metric-dimension formulation has the structure of a classical \textit{set-cover} problem~\cite{caprara2000algorithms}. In set cover, one is given a universe of elements \(U\) and a collection of subsets of \(U\), and seeks a minimum-size subcollection whose union is \(U\). For metric dimension, let \(U\) be the set of all unordered pairs of distinct vertices. For each vertex \(w\in V\), define as above $S_w$ as the set of vertex pairs distinguished by \(w\). A resolving set is then a collection of vertices whose associated sets cover \(U\).
Therefore, computing the metric dimension is equivalent to finding a minimum set cover in this setting.
We use this correspondence when discussing presolve techniques for the ILP formulation.

% ============================================================
\section{Compact and hybrid formulations}
\label{sec:compact}
% ============================================================
A computational bottleneck in the standard formulation is the density of its constraint matrix. Each pairwise resolving constraint has a \(1\)-coefficient for every landmark that distinguishes the corresponding vertex pair. For some pairs, this set is large, whereas its complement is much smaller.

Define the non-distinguishing set
\[
  F(u,v)
  =
  V\setminus D(u,v)
  =
  \left\{
    w\in V:
    \dist(u,w)=\dist(v,w)
  \right\}.
\]

For each pair \(u,v\), the standard resolving constraint is
\[
    \sum_{w\in D(u,v)} x_w \geq 1.
\]
Since \(D(u,v)=V\setminus F(u,v)\), this constraint can be rewritten as
\[
    \sum_{w\in V} x_w-\sum_{w\in F(u,v)}x_w\geq 1.
\]
Let \(z=\sum_{w\in V}x_w\). The resulting complement formulation is
\begin{align}
    \min \quad & z
        \label{eq:compact-objective}\\
    \text{s.t.}\quad
        & z-\sum_{w\in F(u,v)}x_w\geq 1,
        && \forall\,u<v,
        \label{eq:complement-row}\\
        & z=\sum_{w\in V}x_w,
        \label{eq:z-def}\\
        & x_w\in\bits,
        && \forall\,w\in V.
\end{align}
Clearly, this reformulation preserves the feasible solutions in the \(x\)-variables of the standard pairwise constraints~\eqref{eq:standard-pair}.

\subsection{Hybrid row selection}\label{subsec:chf}
From the above result, each resolving constraint can be written either in its direct form, using the set \(D(u,v)\) of landmarks that distinguish \(u\) and \(v\), or in its complement form, using \(F(u,v)=V\setminus D(u,v)\). The two forms are equivalent, but their numbers of nonzero coefficients can differ substantially.

In particular, the direct row has \(|D(u,v)|\) nonzero coefficients,
whereas the complement row has \(|F(u,v)|+1\), counting the coefficient
of \(z\). We therefore choose the representation with fewer
coefficients for each vertex pair:
\[
  \text{row}(u,v)=
  \begin{cases}
    \displaystyle
    \sum_{w\in D(u,v)}x_w\geq 1,
    & |D(u,v)|\leq |F(u,v)|+1,\\[2mm]
    \displaystyle
    z-\sum_{w\in F(u,v)}x_w\geq 1,
    & \text{otherwise}.
  \end{cases}
\]

Here, \(z\) represents the number of selected landmarks and is linked to the binary variables by
\[
z=\sum_{w\in V}x_w.
\]
Applying this choice independently to every pair yields a hybrid formulation that aims to reduce the total number of nonzero coefficients in the resolving constraints.

\begin{proposition}
For every graph $G$, the hybrid formulation has exactly the same feasible binary solutions as the standard metric-dimension ILP.
\end{proposition}

\begin{proof}
Consider any pair of distinct vertices \((u,v)\). If the hybrid formulation selects the direct row, that row is exactly the corresponding constraint in the standard formulation. If it selects the complement row, then \(D(u,v)\) and \(F(u,v)\) partition \(V\).
Using \(z=\sum_{w\in V}x_w\), we obtain
\[
z-\sum_{w\in F(u,v)}x_w
=
\sum_{w\in V}x_w-\sum_{w\in F(u,v)}x_w
=
\sum_{w\in D(u,v)}x_w.
\]
Selecting either representation for each pair preserves the feasible binary solution set.
\end{proof}

\subsection{Bipartite graph reduction}\label{subsec:bgr}

Let $G=(A\cup B,E)$ be bipartite, where $A\cap B=\emptyset$ and every edge connects a vertex in $A$ to a vertex in $B$.
Computing the metric dimension is hard also on this graph class~\cite{DBLP:journals/algorithmica/EpsteinLW15}.

In a bipartite graph, the parity of the distance between two vertices is determined by whether they belong to the same or opposite partitions. In particular, if $u\in A$ and $v\in B$, then for every landmark $w$,
\[
  \dist(u,w)\not\equiv\dist(v,w)\pmod 2.
\]
Consequently, the distances are different.
Mora et al.~\cite[Lemma~7]{mora2022resolving} state this property in terms of pairs at odd distance. We restate it here in terms of the bipartition.

\begin{lemma}\label{lemma:bipartite-parity}
Let $G=(A\cup B,E)$ be a connected bipartite graph. Every landmark distinguishes every pair $u\in A$, $v\in B$.
\end{lemma}

Therefore, resolving constraints for cross-partition pairs are redundant whenever at least one landmark is selected. The reduced model retains only pairs within the same partition:
\begin{align}
  \sum_{w\in D(u,v)}x_w &\geq 1,
  && u,v\in A,\ u<v,
  \label{eq:bip-a}\\
  \sum_{w\in D(u,v)}x_w &\geq 1,
  && u,v\in B,\ u<v.
  \label{eq:bip-b}
\end{align}

For completeness, we mention that we should impose to ensure that at least one landmark is selected by
\[
  \sum_{w\in V}x_w\geq 1.
\]
This is redundant whenever the graph has more than 2 vertices.

\begin{theorem}
For a connected bipartite graph with at least two vertices, the reduced formulation consisting of \eqref{eq:bip-a}, \eqref{eq:bip-b}, and $\sum_{w\in V}x_w\geq 1$ is equivalent to the standard metric-dimension ILP.
\end{theorem}

\begin{proof}
Let \(R=\{w\in V:x_w=1\}\) be the selected landmark set. First, suppose \(R\) is a resolving set. It is nonempty, and it distinguishes every pair of vertices in the same bipartition class, so it satisfies the retained constraints and the nonemptiness constraint.

Conversely, suppose the reduced formulation is satisfied. The nonemptiness constraint ensures that \(R\neq\varnothing\). The constraints \eqref{eq:bip-a} and \eqref{eq:bip-b} ensure that every pair of vertices in the same bipartition class is distinguished by at least one landmark in \(R\). By Lemma~\ref{lemma:bipartite-parity}, every landmark distinguishes every pair of vertices in opposite bipartition classes.
Hence every pair of distinct vertices is distinguished by some landmark in \(R\), so \(R\) is a resolving set.
\end{proof}

The bipartite reduction decreases the number of pairwise constraints from
\(\binom{|A|+|B|}{2}\) to
\[
    \binom{|A|}{2}+\binom{|B|}{2}.
\]
For balanced bipartitions, this eliminates approximately half of the resolving constraints.

\subsection{Formulation presolve}
\label{subsec:presolving}

Before optimization, ILP solvers typically apply presolve procedures to simplify the formulation while preserving its feasible solutions and optimal value~\cite{achterberg2020presolve}. These procedures may eliminate redundant constraints and fix variables value, substitute variables, tighten bounds, and detect infeasibility. By reducing the model size and strengthening its constraints, presolve can accelerate overall solution time.

Many preprocessing techniques are known for set-cover problems~\cite{lemke1971set,achterberg2020presolve}. Since metric dimension can be modelled as a set-cover, these techniques also apply to its formulation; in the following, we briefly describe their use.

\noindent\textit{Row dominance.}
Suppose that two pairs of vertices $(u_1,v_1),(u_2,v_2) \in \binom{V}{2}$ are distinguished by the same set of landmarks, i.e. $D(u_1,v_1)=D(u_2,v_2)$, then the rows in the constraint matrix associated with such pairs have equal support.
More generally, if $D(u_1,v_1)\subseteq D(u_2,v_2)$ holds, together with $x_w\ge 0$ for every $w\in V$, we have
\[
  \sum_{w\in D(u_2,v_2)}x_w\;\ge\;\sum_{w\in D(u_1,v_1)}x_w.
\]
Consequently, the constraint associated with $(u_1,v_1)$ implies the constraint associated with $(u_2,v_2)$, and the latter can be discarded. It is therefore sufficient to retain the rows with inclusion-minimal supports: those supports that do not contain another support as a proper subset.

\noindent\textit{Column dominance.}
For each pair of landmarks $w_1,w_2\in V$, if $S_{w_1}\subseteq S_{w_2}$, then landmark $w_2$ distinguishes every pair distinguished by landmark $w_1$, and possibly more. Because every landmark has the same unit objective coefficient, landmark $w_1$ is dominated by landmark $w_2$ and can be fixed to zero without changing the optimal objective value.

\noindent\textit{Variable fixing.}
If a vertex pair is distinguished by only one landmark \(w\), its resolving constraint has the singleton support \(\{w\}\) and reduces to \(x_w\geq 1\). This can arise after preprocessing, when only one candidate landmark remains available to distinguish the pair. Since \(x_w\) is binary, the constraint forces \(x_w=1\).
An important consequence of this simple preprocessing step is that, once a landmark is fixed to one, every resolving constraint containing its variable is satisfied and can be removed, further reducing the size of the model.

In order to provide a more compact formulation, we will explicitly apply these presolve techniques to the models.

\section{Learning-based approaches to the metric dimension problem}
\label{sec:learning-md}

Recent work has explored graph neural networks (GNNs) as a means of constructing approximate resolving sets for the metric dimension problem.
Rather than solving the associated combinatorial optimization problem directly, these approaches use graph representation learning to identify promising landmark vertices, typically combined with a procedure for improving the resulting candidate solution.

An early contribution in this direction is the hybrid algorithm proposed by Wu et al.~\cite{DBLP:journals/amc/WuWY22}. Their method employs a GNN to assign a score to each vertex, from which a candidate resolving set is sampled.
The quality of this candidate is evaluated through a non-resolving table, which records, for each vertex, the pairs of vertices that it fails to distinguish. In particular, the authors introduce the reward
\[
    R(S) = \frac{1}{|S| + M\,NR_G(S)},
\]
where $NR_G(S)$ denotes the number of vertex pairs that remain indistinguishable using $S$, and $M>0$ is a penalty parameter.
This reward is incorporated into the training loss to guide the GNN towards smaller sets with fewer unresolved pairs. A greedy repair procedure subsequently attempts to remove redundant vertices while preserving the resolving property. The authors investigate several GNN architectures on random and complex network instances. Their experiments show that the performance depends substantially on both the architecture and the structural properties of the input graph; in particular, the learning-based method is competitive on several random graph families, while its accuracy deteriorates on some complex networks.

A subsequent approach is \maskgnn, introduced by Sun~\cite{DBLP:journals/ijon/Sun23} as part of the \textit{Pretraining Position-aware Graph Neural Networks (PP-GNN)} framework. \maskgnn adopts a self-supervised formulation in which a GNN encoder learns a binary mask identifying the vertices to be selected as landmarks. The method is based on a self-expressive objective: the latent representations of the vertices, after applying the learned mask, are trained to retain enough information to identify the original vertices.
The objective combines a classification loss with a regularization term penalizing the number of selected vertices. A Gumbel--Softmax estimator makes it possible to optimize the discrete selection mask using gradient-based methods. The authors provide a construction showing that the global minimum of the proposed surrogate objective coincides with a minimum resolving set. In practice, the optimization is non-convex and the reward
\[
    R_G(S) = \frac{1}{|S| + |V|\,NR_G(S)}
\]
is used to evaluate and retain the best candidate, rather than being directly included in the \maskgnn training loss. As in the previous approach, a greedy post-processing procedure is used to remove redundant landmarks. The resulting metric basis is then used by PP-GNN to construct position-aware node representations for downstream graph learning tasks.

In their experiments on five families of random and complex graphs with $100$ vertices, Sun reports that \maskgnn achieves higher rewards than the HybridGNN baseline and results comparable to integer programming on most of the tested families, with substantially lower computational time. 

We compare with \maskgnn in our experimental evaluation.

% ============================================================
\section{Experimental Evaluation}
\label{sec:experiments}
% ============================================================

In this section we describe the experimental experience carried out to assess the improvements obtained by the techniques proposed in the previous sections.
In particular, we are interested in showing (i) the applicability limits of the standard formulation; (ii) if the compact formulation, moves toward resolving such limits; (iii) if the tradeoff between preprocessing time and model size reduction is favorable.

\subsection{Dataset} Table~\ref{tab:inputs} reports the main information regarding the considered graphs.
Column $G$ reports the name of the instances, followed by the shortened name used in the analysis. Column \textit{Type} specifies the nature of the network, while column \textit{Bipartite} specifies if the input graph is bipartite (\vero) or not (\falso). Finally, the last two columns give the order and the size of each graph, respectively.
All the input graphs are obtained from the publicly available \textit{Netzschleuder} network repository~\cite{peixoto2020netzschleuder}.

\begin{table}
  \caption{Input graphs.}
  \label{tab:inputs}
  \centering
  \resizebox{.7\columnwidth}{!}{
  \begin{tabular}{lccccc}
    \toprule
    \textbf{G} & \textbf{Short} & \textbf{Type} & \textbf{Bipartite} & \textbf{V} & \textbf{E} \\
    \midrule
    AminerDM & \aminerdm & Collaboration & \vero & 5606 & 6176 \\
    Copenhagen FB & \copenhagen & Social & \falso & 800 & 6429 \\
    Crime & \crime & Social & \vero & 1380 & 1476 \\
    CS PhD & \csphd & Collaboration & \falso & 1025 & 1043 \\
    Diseasome & \diseasome & Biological & \vero & 1419 & 1550 \\
    FilmTrust & \filmtrust & Ranking & \vero &  3579 & 35494 \\
    Hosford & \hosford & Biological & \vero & 443 & 1010 \\
    House104 & \house & Political & \vero & 1766 & 551341 \\
    KDL Internet & \kdl & Internet & \falso & 754 & 899 \\
    NetScience & \netscience & Collaboration & \falso & 1461 & 2742 \\
    NewZeland Collab & \nzcollab & Collaboration & \falso & 1511 & 4273 \\
    Pokemon & \pokemon & Fictional & \vero &  2136 & 99509 \\
    Pollination & \pollination & Biological & \vero & 1884 & 15255 \\
    Product Space HS & \pshs & Product export & \falso & 866 & 2532 \\
    Slovenian CS & \slovcs & Collaboration & \falso & 262 & 596 \\
    Wikipedia Map Science & \wikiscience & Web Page Similarity & \falso & 687 & 6523 \\
    \bottomrule
  \end{tabular}
  }
\end{table}

\subsection{Experimental setup}
Each ILP formulation has been solved by Gurobi 14~\cite{gurobi} using the corresponding Python library.
In what follows, \standardf refers to the standard formulation~\eqref{eq:standard-objective}--\eqref{eq:standard-binary}. For the compact hybrid formulation, we distinguish between:
\begin{itemize}
  \item \compactf : the compact, hybrid formulation of Section~\ref{subsec:chf} with no dominance reduction applied. If the input graph is bipartite, the formulation is further reduced by the rules given in Section~\ref{subsec:bgr};
  \item \compactplusf : the compact hybrid formulation \compactf with column dominance and same-row removal;
  \item \compactplusplusf : same as \compactplusf with also row dominance checks as a preprocessing step.
\end{itemize}   

Column dominance appears in both of the preprocessed formulations since it is relatively fast to produce.
Row dominance instead is far more expensive to compute exhaustively, since it could require $O(|V|^4)$ row support comparisons.
In fact, the preprocessing implementation starts with a sequence of reductions applied to the pairwise resolving constraints. First, the constraints are generated and identical rows are merged, ensuring that each distinct row support occurs only once. When row-dominance reduction is enabled, the remaining supports are compared by set inclusion, and whenever one support is contained in another, the constraint associated with the larger support is removed.

The column-based reductions are then applied to the resulting collection of supports. In particular, singleton supports are identified and the corresponding landmark variables are fixed to one, after which all constraints already satisfied by these forced variables are removed. Landmarks that do not occur in any of the remaining rows are then fixed to zero. Finally, column dominance is detected by comparing the distance partitions induced by each landmark. This allows dominated landmarks to be identified without explicitly constructing their resolving coverage sets.

Overall, preprocessing time was capped at 20 minutes to avoid bottlenecks in its computation.
We recall that reaching the preprocessing time limit does not affect the validity of the resulting ILP. The preprocessing procedures are designed to remove redundant constraints; those that have not been examined when the time budget expires are retained in the model.

For experimental completeness, we also compare ILP formulations with state of the art GNN method, namely \maskgnn.
We consider the implementation from \url{https://github.com/shiningsunnyday/PP-GNN}.

The experiments were run on a workstation with AMD EPYC 7282 32-core 3.2GHz CPU, 504GB RAM, Ubuntu 20.04.6.
For each combination of input graph and computational method, we set a one hour time limit and a memory cap of 128GB to reflect common resource availabilities.

\subsection{Analysis}
The results of our experimental evaluation are reported in Table~\ref{tab:formulationcomparison}. Column $G$ contains the abbreviated names of the graph instances, while column \optimum reports the metric dimension of each graph, when known. Otherwise, the best feasible solution value obtained is reported, marked with an asterisk ($^*$).

For each formulation, the table reports the following quantities:
\begin{itemize}
  \item \nonzeros: the number of non-zero entries in the constraint matrix;
  \item \presolve: the time, in seconds, required by the ad-hoc preprocessing
  procedure, when applicable;
  \item \runtime: the total Gurobi runtime, in seconds;
  \item \gap: the percentage gap between the best primal solution (BP) and
  the best dual bound (BD) at the time limit, normalized by the best primal
  value, namely
  \[
    \frac{\text{BP}-\text{BD}}{\text{BP}}.
  \]
\end{itemize}

Since \maskgnn is a heuristic method, we report different statistics to assess the quality of the solutions it produces. Specifically,
\begin{itemize}
    \item \textsc{size}: the cardinality of the vertex subset returned by the algorithm;
    \item \runtime: the computational time required by the method, in seconds;
    \item \textsc{unres}: the number of vertex pairs that remain indistinguishable with respect to the selected subset.
\end{itemize}
In particular, a nonzero value in the \textsc{unres} column indicates that the returned subset is not a resolving set.

The notation \tlr in the \runtime column indicates that the corresponding approach reaches the time limit on the considered instance, while \oom in the \nonzeros column indicates that the memory limit is reached.

\begin{table*}
  \caption{Experimental comparison of the considered approaches.}
  \label{tab:formulationcomparison}
  \centering
  \resizebox{\linewidth}{!}{
    
  \begin{tabular}{@{}lc ccc ccc cccc cccc| ccc @{}}
    \toprule
    \multirow{2}{*}{\textbf{G}} & \multirow{2}{*}{\optimum}
    & \multicolumn{3}{c}{\standardf}
    & \multicolumn{3}{c}{\compactf}
    & \multicolumn{4}{c}{\compactplusf}
    & \multicolumn{4}{c}{\compactplusplusf}
    & \multicolumn{3}{c}{\maskgnn}
    \\
    \cmidrule(lr){3-5}
    \cmidrule(lr){6-8}
    \cmidrule(lr){9-12}
    \cmidrule(lr){13-16}
    \cmidrule(lr){17-19}
    &
    & \nonzeros & \runtime & \gap
    & \nonzeros & \runtime & \gap
    & \nonzeros & \presolve & \runtime & \gap
    & \nonzeros & \presolve & \runtime & \gap 
    & \textsc{size} & \runtime & \textsc{unres} 
    \\
    \midrule
    \aminerdm & 819
    & \oom & - & -
    & 859M & 1366.17 & 0
    & 34.1M & 52.05 & 89.75 & 0
    & 20M & 1200 & 43.66 & 0
    & 1324 & \tlr & 341
    \\
    \copenhagen & 15$^*$
    & 142.7M & \tlr & 51.4
    & 101.2M & \tlr & 46.7
    & 98.2M & 1.43 & \tlr & 50
    & 25.9M & 862.03 & \tlr & 46.7
    & 156 & \tlr & 0
    \\
    \crime & 471
    & 927.5M & 1025.88 & 0
    & 58.7M & 35.53 & 0
    & 1.4M & 4.99 & 1.29 & 0
    & 4K & 69.86 & 0.02 & 0
    & 620 & \tlr & 237
    \\
    \csphd & 535
    & 491.5M & 512.52 & 0
    & 38.1M & 17.53 & 0
    & 724.2K & 5.23 & 0.45 & 0
    & 6.2K & 68.02 & 0.01 & 0
    & 520 & \tlr & 496
    \\
    \diseasome & 648
    & 1.3B & 1458.78 & 0
    & 101.5M & 61.23 & 0
    & 3M & 6.65 & 2.63 & 0
    & 8.2K & 211.53 & 0.02 & 0
    & 695 & \tlr & 708
    \\
    \filmtrust & 1257$^*$
    & \oom & - & -
    & \oom & - & -
    & 825.5M & 77.23 & \tlr & 0.47
    & 804.6M & 1200 & \tlr & 0.48
    & 1757 & \tlr & 7981
    \\
    \hosford & 110
    & 37.7M & 20.50 & 0
    & 3.8M & 5.02 & 0
    & 1.1M & 0.32 & 2.92 & 0
    & 2K & 14.82 & 0.02 & 0
    & 221 & \tlr & 25
    \\
    \house & 208$^*$
    & 1B & \tlr & 7.63
    & 48.1M & \tlr & 6.76
    & 48.1M & 22.05 & \tlr & 6.76
    & 48.1M & 1200 & \tlr & 7.37
    & 910 & \tlr & 39
    \\
    \kdl & 22
    & 207.8M & 189.70 & 0
    & 6.1M & 8.36 & 0
    & 2.8M & 0.86 & 6.92 & 0
    & 3.2K & 66.81 & $< 0.01$ & 0
    & 256 & \tlr & 0
    \\
    \netscience & 137
    & 23.1M & 10 & 0
    & 3.2M & 1.89 & 0
    & 230.7K & 0.32 & 0.33 & 0
    & 969 & 5.79 & 0.01 & 0
    & 200 & \tlr & 38
    \\
    \nzcollab & 754
    & 634.8M & 869.43 & 0
    & 501M & 737.15 & 0
    & 158.8M & 11.64 & 327.38 & 0
    & 140.3M & 1200 & 181.99 & 0
    & 708 & \tlr & 3983
    \\
    \pokemon & 154
    & \oom & - & -
    & 269.7M & 495.53 & 0
    & 253.6M & 14.44 & 523.62 & 0
    & 195.8M & 1200 & 357.18 & 0
    & 997 & \tlr & 47
    \\
    \pollination & 389
    & \oom & - & -
    & 539.4M & 754.92 & 0
    & 347.9M & 12.58 & 653.92 & 0
    & 309M & 1200 & 537.95 & 0
    & 909 & \tlr & 434
    \\
    \pshs & 119
    & 282.7M & 230.19 & 0
    & 39M & 45.49 & 0
    & 11.2M & 1.22 & 17.23 & 0
    & 1.2K & 244.25 & $< 0.01$ & 0
    & 445 & \tlr & 20
    \\
    \slovcs & 50
    & 5.3M & 2.28 & 0
    & 1.3M & 1.82 & 0
    & 442.3K & 0.11 & 1.43 & 0
    & 635 & 6.49 & $< 0.01$ & 0
    & 118 & \tlr & 7
    \\
    \wikiscience & 76
    & 107.3M & 142.09 & 0
    & 44.1M & 139.36 & 0
    & 33.5M & 1.07 & 139.93 & 0
    & 1.9K & 437.49 & 0.01 & 0
    & 336 & \tlr & 16
    \\
    \bottomrule
  \end{tabular}
  }
\end{table*}

\noindent{\textbf{Analysis:}} The results in Table~\ref{tab:formulationcomparison} highlight the computational advantages of the proposed compact formulations over the standard set-cover formulation. In particular, they demonstrate that the compact formulations make it possible to tackle instances of the metric dimension problem arising from real-world complex networks with hundreds or even thousands of vertices, which are otherwise difficult to handle using standard ILP formulations.

A first relevant observation concerns the size of the constraint matrices.
The standard formulation reaches the memory limit on four instances, namely \aminerdm, \filmtrust, \pokemon, and \pollination, and reaches the time limit on \copenhagen and \house. The \compactf formulation substantially reduces the number of non-zero entries in the constraint matrix, often by more than one order of magnitude. For example, on \crime the number of non-zeros decreases from $927.5$ million to $58.7$ million, while on \diseasome it decreases from approximately $1.3$ billion to $101.5$ million. Even more noticeable reductions are observed on \house and \kdl, where the corresponding matrices shrink from $1$ billion to $48.1$ million non-zeros and from $207.8$ million to $6.1$ million, respectively.

These reductions translate into improvements in computational performance. The sparse formulation proves optimality on 13 out of the 16 instances, compared with 10 instances for the \standardf formulation. Moreover, while the standard formulation runs out of memory on four instances, the \compactf formulation encounters this limitation only on \filmtrust. The two instances for which the standard and compact formulations fail to close the optimality gap within the time limit are \copenhagen and \house. Nevertheless, the compact formulation improves the final gap on both instances, from $51.4\%$ to $46.7\%$ on \copenhagen and from $7.63\%$ to $6.76\%$ on \house.
The eight non-bipartite instances allow us to assess the effect of the hybrid row representation in isolation, since the parity reduction does not apply. Relative to \standardf, \compactf reduces the number of nonzero coefficients on all eight instances. The reductions range from approximately $21.1\%$ on \nzcollab ($634.8$ to $501$ million) to $97.1\%$ on \kdl ($207.8$ to $6.1$ million).
Both formulations prove optimality on the same seven of these eight instances. On all seven, \compactf also reduces solver time, although the gains vary considerably: the speedup ranges from $1.02\times$ on \wikiscience ($142.09$ to $139.36$ seconds) to $29.24\times$ on \csphd ($512.52$ to $17.53$ seconds). On the remaining instance, \copenhagen, both formulations reach the time limit, with final optimality gaps of $51.4\%$ for \standardf and $46.7\%$ for \compactf.

The additional preprocessing strategies introduced in \compactplusf and \compactplusplusf provide further reductions in the size of the constraint matrices. This is particularly evident for \crime, \csphd, \diseasome, \hosford, \kdl, \pshs, and \wikiscience. For instance, the number of non-zeros for \crime decreases to $1.4$ million in \compactplusf and to only $4$ thousand in \compactplusplusf. Similarly, for \diseasome the matrix is reduced to $3$ million and $8.2$ thousand non-zeros, respectively.
These more aggressive reductions also make it possible to construct models for all the considered instances, including \filmtrust, which exceeds the memory limit under both the \standardf and \compactf formulations.

The benefits of these additional reductions must, however, be considered together with their preprocessing cost. In particular, \compactplusplusf may require a substantial amount of time to identify redundant constraints, reaching the preprocessing limit of $1200$ seconds on several instances. Although this procedure considerably reduces the subsequent optimization time, the reduction in solver time does not always compensate for the additional preprocessing effort. For example, on \crime the solver optimization time decreases from $1.29$ seconds with \compactplusf to just $0.02$ seconds with \compactplusplusf, but the corresponding preprocessing time increases from $4.99$ to $69.86$ seconds.
Likewise, on \diseasome the optimization time decreases from $2.63$ to $0.02$ seconds, while preprocessing increases from $6.65$ to $211.53$ seconds.

Overall, all three compact formulations prove optimality on 13 instances, while the remaining three instances, \copenhagen, \filmtrust, and \house, retain a nonzero optimality gap at the end of the optimization time limit. The additional preprocessing in \compactplusf and \compactplusplusf therefore does not increase the number of instances solved to proven optimality in this experiment, but it can substantially reduce the size of the optimization models and, in several cases, the time required by the solver. The results also show that the most aggressive preprocessing is not necessarily the most efficient choice in terms of total computational time. The \compactf formulation and \compactplusf offer a particularly attractive trade-off between preprocessing effort and optimization performance.

These findings are also significant when compared with the results reported in the existing literature on learning-based approaches to the metric dimension problem. In our experiments, \maskgnn obtains a feasible resolving set only on \copenhagen and \kdl, while the candidates returned for the remaining 14 instances leave at least one pair of vertices indistinguishable. In all cases, the training process reaches the prescribed time limit of approximately one hour. Moreover, even on the two instances for which a feasible candidate is obtained, the corresponding set sizes are $156$ and $256$, respectively, which are considerably larger than the best known values.
For the other instances, the reported sizes cannot be even regarded as feasible upper bounds on the metric dimension, since the corresponding sets do not satisfy the resolving property.

Our results are in constrast with those reported in the GNN literature, mostly due to their specific experimental setting. Both Wu et al.~\cite{DBLP:journals/amc/WuWY22} and Sun~\cite{DBLP:journals/ijon/Sun23} evaluate their learning-based approaches to the metric dimension problem primarily on graph instances with few hundreds of vertices. In contrast, the instances considered here range from $262$ to $5606$ vertices, and therefore provide a substantially more demanding test of the scalability of these methods. Although the \maskgnn paper also considers larger graphs in its downstream position-aware learning experiments, those experiments do not constitute benchmarks for computing the metric dimension itself. The results reported here suggest that the effectiveness of GNN-based approaches on relatively small benchmark graphs does not necessarily carry over to substantially larger real-world networks.
On the ILP side, the integer programming baseline used in both works is based on the distance-difference formulation
\[
    \sum_{k\in V} |d(i,k)-d(j,k)|x_k > 0,
    \qquad \forall\, i\neq j,
\]
first appeared in~\cite{DBLP:journals/dam/ChartrandEJO00}, rather than the standard set-cover formulation \standardf.
Although these formulations are equivalent for binary variables, their linear programming relaxations are not. In the distance-difference formulation, the non-unit coefficients may allow fractional solutions with smaller objective values, resulting in a weaker LP relaxation and potentially less effective branch-and-bound bounds. The set-cover formulation, on the other hand, uses binary coefficients and yields a tighter relaxation. Furthermore, the integer programming experiments in~\cite{DBLP:journals/ijon/Sun23} were carried out using MATLAB's built-in integer programming solver, rather than a dedicated state-of-the-art MIP solver such as Gurobi.

Taken together, these experiments demonstrate that the proposed compact formulations provide, to the best of our knowledge, the first practically effective exact approach for computing the metric dimension, and the associated resolving set, of complex networks. In particular, they make it possible to prove optimality for a large collection of real-world instances that are either intractable or substantially more difficult under the standard formulation.
At the same time, the comparison with learning-based approaches shows that, despite their promising results on smaller benchmark graphs, current GNN-based methods may struggle to produce even feasible resolving sets on larger and more complex networks.
The contribution is also significant in this context: by providing both the optimal solution value and the corresponding resolving set, our method can support supervised learning approaches, improving training quality and potentially enhancing their inference capabilities.

\section{Conclusion}
\label{sec:conclusion}

In this paper, we investigated exact integer linear programming formulations for computing the metric dimension of graphs, with a particular focus on reducing the size and density of the resulting optimization models. Starting from the standard set-cover formulation, we introduced a complement-based representation of pairwise resolving constraints and a hybrid strategy that independently selects, for each vertex pair, the representation with the smallest number of nonzero coefficients. We further exploited the structural properties of bipartite graphs to eliminate redundant constraints between vertices belonging to opposite partitions. Finally, we considered several preprocessing techniques based on row and column dominance, variable fixing, and the removal of redundant constraints.

The experimental evaluation on 16 real-world networks demonstrates the effectiveness of the proposed formulations. In particular, the compact formulations prove optimality on 13 instances, compared with 10 instances for the standard formulation. Moreover, they substantially
reduce the number of nonzero coefficients in the constraint matrices, in some cases by several orders of magnitude. The additional preprocessing strategies make it possible to construct optimization models for all the considered instances, including those that exceed the memory limit under the standard formulation. Our experiments also highlight the trade-off between preprocessing effort and optimization time, showing that the most aggressive reductions are not necessarily the most convenient in terms of overall computational time.

The comparison with the considered learning-based method also highlights the difficulty of obtaining feasible resolving sets on the larger and more complex networks in our benchmark.
In this context, the exact solutions produced by our approach provide ground truth values for the evaluation and development of alternative algorithms.

Several research directions follow naturally from this work.
First, the optimal solutions obtained through integer programming could be exploited as labeled data for training supervised learning methods.
Second, further improvements could be obtained by investigating polyhedral techniques for strengthening the proposed formulations.
The development of new valid inequalities, cutting-plane procedures, and separation algorithms could help close the remaining optimality gaps and extend exact computation to larger graph instances.
A promising direction concerns the development of information-theoretic valid inequalities. The metric dimension problem is closely related to the Minimum Test Set problem, since both seek a minimum collection of distinguishing attributes that uniquely identifies a set of objects. We believe that entropy-based arguments and bounds developed in these research areas could be adapted to the metric dimension formulation to derive valid inequalities.

\section*{Acknowledgements}
Andrea D'Ascenzo is partially supported by the MUR (Italy) Department of Excellence 2023–2027.

ChatGPT (OpenAI; GPT-6) was used to assist with revising the language and presentation of this paper and refactoring its Python implementation. The author devised and verified all technical content.
% ============================================================
% References
% ============================================================
\bibliographystyle{plain}
\bibliography{mdbiblio}
\end{document}